\documentclass[11pt,a4paper]{article}
\usepackage[T1]{fontenc}
\usepackage{lmodern}
\usepackage[a4paper,margin=29mm]{geometry}
\usepackage{amsmath,amssymb,amsthm,booktabs}
\usepackage[hidelinks]{hyperref}
\hypersetup{pdftitle={Diophantine quadruples with three distinct parameters},
  pdfauthor={Krzysztof Wojewoda}}

\newtheorem{theorem}{Theorem}
\newtheorem{lemma}[theorem]{Lemma}
\newtheorem{proposition}[theorem]{Proposition}

\newcommand{\D}{\mathrm D}

\title{\Large\bfseries Diophantine quadruples with three distinct parameters}
\author{Krzysztof Wojewoda\\[4pt]
\small School of Computing and Mathematical Sciences, University of Leicester\\
\small \href{mailto:kw326@student.le.ac.uk}{\texttt{kw326@student.le.ac.uk}}}
\date{}

\begin{document}
\maketitle

\begin{abstract}
A \(\D(n)\)-tuple is a set of distinct nonzero integers such that the
product of any two distinct entries plus \(n\) is an integer square.
We give a search for quadruples with two distinct nonzero parameters
separated by a prescribed positive gap \(h\). Factoring a difference
of squares equal to \(h\) gives a finite list of possible shifted pair
products. The equality of the products of opposite pairs lets us
recover both parameters from three concurrent lines and reconstruct
the quadruple. We prove that the search is exhaustive at each fixed
gap without separate bounds on the entries or the individual
parameters. A subsequent divisor calculation determines all nonzero
parameters of each recovered quadruple. A sweep through
\(h=9\,250\,000\,000\) found the first quadruple with three distinct
nonzero parameters, answering Dujella's Problem~5.14 affirmatively.
Over the bounded test regions, the fixed-gap implementation returned
the same records in less time than an implementation of the
graph-first search of Dujella and Petri\v{c}evi\'c.


\end{abstract}

\section{Introduction}

Throughout, zero is allowed as an integer square.
Ad\v{z}aga, Dujella, Kreso and Tadi\'c studied triples with property
\(\D(n)\) for several distinct values of \(n\)
\cite{adkt-triples,adkt-notes}. Dujella and Petri\v{c}evi\'c showed
that infinitely many essentially different quadruples have two distinct
nonzero parameters \cite{dujella-petricevic}. Their computational
search fixed a parameter \(n_1\), found \(\D(n_1)\)-quadruples as
\(4\)-cliques in a graph, and looked for a second parameter using
Stoll's \texttt{ratpoints}. Dujella asked whether a quadruple can
have three distinct nonzero parameters \cite[Problem~5.14]{open}.

We fix the difference \(h\) between two parameters. The six shifted
pair products must then belong to a finite set of squares determined
by \(h\). We exploit the products of opposite pairs to recover both
parameters by intersecting lines, and then use the divisor method to
look for a third parameter. The following example answers Dujella's
question affirmatively.

\begin{theorem}\label{thm:witness}
The integer quadruple
\[
  A=\{-29\,791,\ 77\,841,\ 100\,625,\ 216\,000\}
\]
has property \(\D(n)\) for exactly three nonzero integers \(n\), namely
\[
  n_1=6\,448\,694\,400,\qquad
  n_2=9\,977\,486\,400,\qquad
  n_3=33\,838\,347\,600.
\]
\end{theorem}

The proof is given in Section~\ref{sec:witness}. The example
is recorded in Dujella's updated problem list \cite[Problem~5.14]{open}.

\section{Reconstruction at a fixed gap}\label{sec:method}

\subsection{Finding pairs of squares at a fixed gap}

\begin{lemma}\label{lem:labels}
For an integer \(h>0\), let \(\mathcal L_h\) be the set of nonnegative squares
\(u^2\) for which \(u^2+h=v^2\) for some integer \(v\ge0\). Then
\[
  \mathcal L_h=\left\{\left(\frac{g-f}{2}\right)^2:
       fg=h,\quad 1\le f\le g,\quad f\equiv g\pmod 2\right\}.
\]
\end{lemma}

\begin{proof}
From \(v^2-u^2=h\), take \(f=v-u\) and \(g=v+u\). Conversely,
the displayed conditions make \((g-f)/2\) and \((g+f)/2\)
nonnegative integer roots whose squares differ by \(h\).
\end{proof}

For odd \(h\), both factors in every factor pair are odd. For \(4\mid h\),
both factors in an eligible pair are even, and dividing each by two
gives a factor pair of \(h/4\). For \(h\equiv2\pmod4\) there are no
factor pairs of the same parity. Thus, with \(K=h\) for odd \(h\) and
\(K=h/4\) for \(4\mid h\), we have
\[
  |\mathcal L_h|=\left\lceil\frac{\tau(K)}{2}\right\rceil,
\]
where \(\tau(K)\) counts the positive divisors of \(K\). The lower root
\((h/f-f)/2\) is strictly decreasing in the smaller factor \(f\).
An equal factor pair gives the label zero. See Nyblom
\cite[Theorem~1.1]{nyblom} for counts of these representations.

\subsection{Finding quadruples by parameter gap}

Suppose \(A=\{a,b,c,d\}\) has property \(\D(n)\) for \(n=m\) and
\(n=m+h\), where \(h>0\). For any two distinct entries \(x,y\) of \(A\),
write
\[
  xy+m=u^2,\qquad xy+m+h=v^2.
\]
Subtracting gives \(v^2-u^2=h\). Thus, once we fix \(h\), we can
list the possible values of \(xy+m\) before we know \(m\) or any of
the four entries. We call \(xy+m\) the label of the pair \(x,y\).

We group the six labels into three pairs by matching products that do
not share an entry. This gives the pairs
\[
  (ab+m,cd+m),\qquad (ac+m,bd+m),\qquad (ad+m,bc+m).
\]
Subtracting \(m\) from each label gives the original products. Taking
the product in each of the three pairs gives the same value,
\[
  ab\cdot cd=ac\cdot bd=ad\cdot bc=abcd.
\]
Dra\v{z}i\'c and Kazalicki use this identity to reconstruct rational
\(\D(q)\)-quadruples for a fixed parameter \(q\) and a fixed product
\cite[Section~1]{drazic-kazalicki}. Here we use it to recover an
unknown integer parameter from a prescribed gap.

For a candidate pair of labels \((p_i,q_i)\), expanding the product
after subtracting \(m\) gives
\[
  (p_i-m)(q_i-m)=m^2+p_iq_i-(p_i+q_i)m.
\]
Since \(m^2\) is common to all pairs, associate to the pair the line
\[
  F_i(t)=p_iq_i-(p_i+q_i)t.
\]
Two lines agree at \(t=m\) exactly when the corresponding pairs
give the same product after subtracting \(m\). The reconstruction
proceeds as follows.

\begin{enumerate}
\item Form a line for each unordered pair of labels \(p_i,q_i\in \mathcal L_h\),
      allowing the same label to occur twice.
\item For two lines with different slopes, solve \(F_1(m)=F_2(m)\).
      The candidate lower parameter is
      \[
        m=\frac{p_1q_1-p_2q_2}{(p_1+q_1)-(p_2+q_2)}.
      \]
      Require that \(m\) is an integer and both \(m,m+h\) are nonzero.
      Put \(\Pi=(p_1-m)(q_1-m)\), and require \(\Pi\ne0\).
\item Take each distinct third line through this intersection. Its
      label pair gives \((p_3-m)(q_3-m)=\Pi\).
\item Choose \(x,y,z\), one product from each pair after subtracting
      \(m\), to play the roles of \(ab,ac,ad\). Since
      \((ab)(ac)(ad)/(abcd)=a^2\), require that \(xyz/\Pi\) is a positive
      integer square and put
      \[
        a=\sqrt{xyz/\Pi},\qquad b=x/a,\qquad c=y/a,\qquad d=z/a.
      \]
      Try each such choice of \(x,y,z\), keeping the quadruple if its
      four entries are distinct nonzero integers.
\end{enumerate}

\begin{proposition}\label{prop:complete}
Fix a positive integer \(h\). The construction finds every quadruple
with two distinct nonzero parameters separated by \(h\), and recovers
every such parameter pair. Quadruples are identified up to ordering and
simultaneous negation. For this fixed gap, the search is finite without
bounds on the entries or the individual parameters.
\end{proposition}

\begin{proof}
The reconstructed entries satisfy \(abcd=xyz/a^2=\Pi\). Thus
\(cd=\Pi/x\), \(bd=\Pi/y\) and \(bc=\Pi/z\) are the unused
products in the three pairs after subtracting \(m\). All six products shifted by
\(m\) belong to \(\mathcal L_h\), which verifies both parameters.

Conversely, suppose a quadruple \(\{a,b,c,d\}\) supports parameters
\(m,m+h\). All six labels belong to \(\mathcal L_h\), and the three lines from
its opposite pairs meet at \(t=m\). The sums in the first two pairs
differ by
\[
  (ab+cd+2m)-(ac+bd+2m)=(a-d)(b-c)\ne0.
\]
Relabelling gives the same conclusion for the other comparisons.
The construction therefore finds the correct \(m,\Pi\) and tries
\(x=ab,y=ac,z=ad\). Taking the positive square root recovers the
entries up to simultaneous negation. Since \(\mathcal L_h\) is finite, the
search at a fixed gap needs no bounds on the entries or the two
parameters.
\end{proof}

\section{Additional parameters and implementation}\label{sec:implementation}

\subsection{Testing a recovered quadruple}

Let \(L<H\) be two different pair products of a recovered quadruple,
and write \(\Delta=H-L\). If \(L+n=s^2\) and \(H+n=t^2\) with
\(0\le s<t\), then \((t-s)(t+s)=\Delta\). The set of candidates for \(n\)
from these two products is therefore
\[
  \left\{\left(\frac{g-f}{2}\right)^2-L:
     fg=\Delta,\quad 1\le f\le g,\quad f\equiv g\pmod2\right\}.
\]
This is the two-product form of the divisor method of Ad\v{z}aga et al.\
\cite[Proposition~1]{adkt-notes}. Discarding \(n=0\) and testing the
remaining distinct pair products gives all nonzero parameters of the
quadruple. In the implementation, pairs of products are tried in
increasing order of their gaps until one gap can be factored within the
supported range.

The same label set gives a finite search for quintuples with the
same two parameters \(m\) and \(m+h\), as required for Problem~5.15
of \cite{open}. For any fixed \(a\in A\), an additional entry \(e\)
must be of the form \((\ell-m)/a\) for some \(\ell\in\mathcal L_h\).
For each nonzero integer \(e\notin A\) of this form, one tests
\(xe+m\in\mathcal L_h\) for the other three entries \(x\in A\).
If all three tests pass, \(A\cup\{e\}\) is both a \(\D(m)\)- and a
\(\D(m+h)\)-quintuple.

\subsection{Enumeration and cost}

For each fixed line, the worker groups later lines by their integer
intersection parameter \(m\) with that line. It attempts reconstruction
when two later lines occur in the same group. If \(k=|\mathcal L_h|\), the
number of lines is \(M=k(k+1)/2\), giving at most
\(\binom{M}{2}\) line-pair comparisons before accounting for
reconstructions. Any three distinct nonzero entries already have three
distinct pair products, so a gap with \(k<3\) can be skipped. This explains
why the time per gap varies. For instance, at \(h=18\,623\,404\,800\)
there are \(1\,008\) labels and about \(1.29\cdot10^{11}\) line-pair
comparisons. A local sample of about \(16\) million comparisons
at this gap extrapolates to roughly \(15\) hours on one core.

\subsection{Integer precision}

The production search uses Python's arbitrary-precision integers for
label formation, intersections, reconstruction and all square tests.
Integer remainders check divisibility, and \texttt{math.isqrt} supplies
exact integer square roots. At \(h=9\,249\,999\,975\), for example,
the pair \((1,h)\) produces a \(65\)-bit label and pairing that label
with itself produces a \(129\)-bit line intercept.

The factoriser accepts positive inputs below \(2^{64}\). It uses
trial division and Pollard--Brent splitting \cite{brent}, with
Miller--Rabin tests on the first twelve prime bases. These bases suffice
in this range by Sorenson and Webster \cite[Theorem~1.1]{sorenson-webster}.
The initial factorisation takes \(h\) as input. For the
additional-parameter test, if \(\Delta=H-L\ge2^{64}\), the known
parameter \(m\) gives \(L+m=u^2\) and \(H+m=v^2\), so
\(\Delta=(v-u)(v+u)\). Both lower roots are at most \((h-1)/2\)
by Lemma~\ref{lem:labels}, and hence
\[
  0<v-u\le v+u\le h-1.
\]
The two factors can therefore be factored separately and their prime
exponents combined. This respects the factoriser's input limit
for every \(1\le h<2^{64}\). The time required to search any such gap
depends on its label count.

\section{Computational results}\label{sec:computations}

\subsection{Search range and verification}\label{sec:witness}

We ran the fixed-gap search on the University of Leicester's ALICE
High Performance Computing System. The initial sweep covered
\(1\le h\le 2\,000\,000\,000\) and gave no examples for Problems~5.14
or~5.15. The extension covered \(2\,000\,000\,001\le h\le
9\,250\,000\,000\). The quadruple in Theorem~\ref{thm:witness} was
found at \(h=3\,528\,792\,000\) and was the only witness to
Problem~5.14 in the completed sweep. We counted each quadruple once
up to permutation and simultaneous negation, with scaled copies
counted separately. A further search is in progress.

\begin{proof}[Proof of Theorem~\ref{thm:witness}]
Write the entries of \(A\) as \(a,b,c,d\) in the order given in the theorem.
The six rows of Table~\ref{tab:certificate} verify the square conditions
at each of \(n_1,n_2,n_3\).

\par\medskip
\noindent\begin{minipage}{\linewidth}
\makeatletter
\def\@captype{table}
\makeatother
\centering
\begin{tabular}{@{}lrrr@{}}
\toprule
Pair \(x,y\) & \(\sqrt{xy+n_1}\) & \(\sqrt{xy+n_2}\) & \(\sqrt{xy+n_3}\)\\
\midrule
\(a,b\) & \(64\,263\)  & \(87\,513\)  & \(177\,537\)\\
\(a,c\) & \(58\,745\)  & \(83\,545\)  & \(175\,615\)\\
\(a,d\) & \(3\,720\)   & \(59\,520\)  & \(165\,540\)\\
\(b,c\) & \(119\,505\) & \(133\,455\) & \(204\,135\)\\
\(b,d\) & \(152\,520\) & \(163\,680\) & \(225\,060\)\\
\(c,d\) & \(167\,880\) & \(178\,080\) & \(235\,740\)\\
\bottomrule
\end{tabular}
\caption{Square roots for the recovered quadruple.}
\label{tab:certificate}
\end{minipage}\par\medskip

For this quadruple, taking \(L=ac=-2\,997\,719\,375\) and
\(H=ab=-2\,318\,961\,231\) gives the product gap
\(H-L=2^8\cdot31^3\cdot89\). The divisor method gives \(28\)
candidates. Checking the other four products leaves precisely
\(n_1,n_2,n_3\).
\end{proof}

\subsection{Comparison with a fixed-parameter search}

We compared C++ implementations of the two search strategies on the
same Intel Core i5-10300H laptop, using GCC~14.2 at \texttt{-O2}.
The graph-first implementation fixes \(n_1\) and puts an edge between
\(x\) and \(y\) when \(xy+n_1\) is a square. A \(4\)-clique yields a
\(\D(n_1)\)-quadruple. We follow \cite[Section~2]{dujella-petricevic}
in using Stoll's \texttt{ratpoints}~2.1.3 \cite{stoll} to find candidates
for \(n_2\) from the curve
\[
  Y^2=\prod_{\{x,y\}\subset A}(X+xy),
\]
and we then test the six factors individually. We remove paired
copies of repeated factors before the curve search and test the
roots of those factors separately.

The sweeps in Table~\ref{tab:sweep} impose the same bounds on absolute
entries \((B)\), absolute parameters \((P)\) and the positive gap
\((H)\). For each clique, graph first uses the inclusive interval
\([\ell,u]\), where
\[
  \ell=\max\bigl(n_1+1,-\min_{\{x,y\}\subset A}xy\bigr),\qquad
  u=\min(P,n_1+H).
\]
Each search finished its full test region and returned the
same records \((A,n_1,n_2)\), with permutations and simultaneous
negation identified. Scaled copies are counted separately. The regions
were chosen to include published controls and some scalings.
\begin{table}[htbp]
\centering
\begin{tabular}{@{}rrrrrr@{}}
\toprule
\(B\) & \(P\) & \(H\) & Records & Fixed gap (s) & Graph first (s)\\
\midrule
\(400\)    & \(41\,000\) & \(24\,000\) & \(7\)  & \(0.0558\) & \(5.5916\)\\
\(1\,517\) & \(84\,800\) & \(72\,000\) & \(20\) & \(0.3775\) & \(71.7083\)\\
\bottomrule
\end{tabular}
\caption{Complete sweeps under shared bounds. The first row gives the
median of five runs. The second gives the mean of two runs with the
method order reversed.}
\label{tab:sweep}
\end{table}

The fixed-gap implementation completed both shared-region sweeps
sooner. In the larger region, the graph-first sweep took about \(190\)
times as long.

In a separate test, we timed recovery of the quadruple in
Section~\ref{sec:witness} using its two smaller parameters. Both methods used \(B=216\,000\)
and \(P=n_2\). The fixed-gap method was given \(h=n_2-n_1\), and
graph first was given \(n_1\). In both cases the timer stopped when the
target two-parameter record was found. The fixed-gap implementation
took \(0.183\) seconds on average over three runs. Graph first with
\texttt{ratpoints} took \(324.83\) seconds in one run and examined
\(267\) cliques. With the divisor method in place of \texttt{ratpoints},
graph first examined the same number of cliques and took \(4.057\)
seconds on average over three runs. The large-example C++ benchmark
uses widened integer arithmetic and the stated entry and parameter
caps. These timings describe recovery of this particular record from
the stated starting inputs. The computation of a third parameter
takes place after the timed interval.

In the sweeps, the \texttt{ratpoints} height bound was
\(\max(1,|\ell|,|u|)\), with denominator fixed at \(1\) and one
interval \([\ell-1/4,u+1/4]\). In the large-example test, the integer
interval \([n_1+1,P]\) was split into blocks of at most
\(2^{31}-1\) integers. In each block \([\ell,u]\) we used the
translated coordinate \(X-c\), with \(c=\lfloor(\ell+u)/2\rfloor\),
and applied the same interval and height rules to the translated
endpoints. Both tests used GMP~6.3.0 and the library flag
\texttt{RATPOINTS\_NO\_Y}. The sieve settings \texttt{sp1},
\texttt{sp2}, \texttt{num\_primes} and \texttt{max\_forbidden}
were set to \(-1\), \texttt{array\_size} to \(0\), and
\texttt{sturm} to \(-1\).

\section{Further questions}

Theodor Eng{\o}y subsequently found a quadruple with all four
entries positive,
\[
  \{119\,164,\ 1\,026\,256,\ 21\,437\,500,\ 132\,137\,500\},
\]
with parameters \(1\,323\,465\,775\,625\),
\(23\,894\,842\,160\,000\) and \(65\,800\,285\,040\,000\).
Dujella records this example in \cite[Problem~5.14]{open} and
\cite[Section~5.4.2]{addenda}.
It remains open whether there are infinitely many nonproportional
integer quadruples with three distinct nonzero parameters. Scaling
the entries by a nonzero integer \(k\) sends \(n\) to \(k^2n\),
so a single example already gives infinitely many proportional ones.

\subsection*{Tool and resource disclosure}
ChatGPT assisted with developing the search code and preparing this
manuscript. Section~\ref{sec:computations} describes the computing
resources used for the search and timing comparisons.

\subsection*{Code availability}
Version~1.0.0 of the accompanying repository contains the production
search, benchmark programs and raw timings, reproduction instructions,
a witness verification script and the ALICE completion records for both
gap sweeps \cite{wojewoda-code}.


\begin{thebibliography}{10}

\bibitem{adkt-notes}
N.~Ad\v{z}aga, A.~Dujella, D.~Kreso and P.~Tadi\'c,
\emph{On Diophantine \(m\)-tuples and \(\D(n)\)-sets},
RIMS K\^oky\^uroku \textbf{2092} (2018), 130--137.

\bibitem{adkt-triples}
N.~Ad\v{z}aga, A.~Dujella, D.~Kreso and P.~Tadi\'c,
\emph{Triples which are \(\D(n)\)-sets for several \(n\)'s},
J. Number Theory \textbf{184} (2018), 330--341.

\bibitem{brent}
R.~P. Brent,
\emph{An improved Monte Carlo factorization algorithm},
BIT \textbf{20} (1980), 176--184.

\bibitem{drazic-kazalicki}
G.~Dra\v{z}i\'c and M.~Kazalicki,
\emph{Rational \(\D(q)\)-quadruples},
Indag. Math. (N.S.) \textbf{33} (2022), 440--449.

\bibitem{addenda}
A.~Dujella,
\emph{Diophantine \(m\)-tuples and Elliptic Curves --- Errata et addenda},
online supplement, accessed 17 December 2026.
\url{https://web.math.pmf.unizg.hr/~duje/diophell-errata.html}.

\bibitem{open}
A.~Dujella,
\emph{Open problems on Diophantine \(m\)-tuples and elliptic curves},
version of 16 December 2026, accessed 17 December 2026.
\url{https://web.math.pmf.unizg.hr/~duje/pdf/open2.pdf}.

\bibitem{dujella-petricevic}
A.~Dujella and V.~Petri\v{c}evi\'c,
\emph{Diophantine quadruples with the properties \(\D(n_1)\) and \(\D(n_2)\)},
Rev. R. Acad. Cienc. Exactas F\'is. Nat. Ser. A Mat. RACSAM
\textbf{114} (2020), Article 21.

\bibitem{nyblom}
M.~A. Nyblom,
\emph{On the representation of the integers as a difference of squares},
Fibonacci Quart. \textbf{40} (2002), 243--246.

\bibitem{sorenson-webster}
J.~P. Sorenson and J.~Webster,
\emph{Strong pseudoprimes to twelve prime bases},
Math. Comp. \textbf{86} (2017), 985--1003.

\bibitem{stoll}
M.~Stoll,
\emph{Documentation for the ratpoints program},
arXiv:0803.3165, version~4 (2014).
\url{https://arxiv.org/abs/0803.3165v4}.
Source for \texttt{ratpoints}~2.1.3, accessed 17 December 2026.
\url{https://sources.debian.org/src/ratpoints/1:2.1.3-2/}.

\bibitem{wojewoda-code}
K.~Wojewoda,
\emph{Diophantine quadruples with three distinct parameters: code and
computational records}, GitHub, version~1.0.0 (2026).
\par
{\raggedright\noindent
\url{https://github.com/krzysztof-wojewoda/diophantine-quadruples-three-parameters/releases/tag/v1.0.0}.\par}

\end{thebibliography}
\end{document}